\documentclass[11pt,reqno]{amsart}

\usepackage{lmodern}
\usepackage{microtype}
\usepackage[english]{babel}
\usepackage{mathtools}
\usepackage{amssymb,mathrsfs}
\usepackage[hidelinks]{hyperref}
\usepackage[hyperpageref]{backref}
\usepackage[msc-links]{amsrefs}
\usepackage[capitalize,nameinlink,noabbrev]{cleveref}
\hypersetup{
  pdftitle={Bounded Jensen measures on the infinite polydisc and extension of
      Nevanlinna functions to l2},
  pdfauthor={Øistein Søvik}
}

\theoremstyle{plain}
\newtheorem{theorem}{Theorem}
\newtheorem{lemma}{Lemma}
\newtheorem{question}{Question}
\theoremstyle{remark}

\DeclarePairedDelimiter{\abs}{\lvert}{\rvert}
\DeclarePairedDelimiter{\norm}{\lVert}{\rVert}
\DeclarePairedDelimiterX{\set}[1]{\{}{\}}{#1}
\DeclarePairedDelimiterX{\intoc}[2]{\lparen}{\rbrack}{#1,#2}
\DeclarePairedDelimiterX{\intco}[2]{\lbrack}{\rparen}{#1,#2}
\newcommand{\C}{\mathbb C}
\newcommand{\D}{\mathbb D}
\newcommand{\R}{\mathbb R}
\newcommand{\T}{\mathbb T}
\newcommand{\E}{\mathbb E}
\newcommand{\Prob}{\mathbb P}
\newcommand{\N}{\mathscr N}
\newcommand{\Hs}{\mathscr H}
\newcommand{\Pol}{\mathcal P_\infty}
\newcommand{\Bl}{\mathcal B}
\newcommand{\mre}{\operatorname{Re}}
\newcommand*{\dd}{\mathop{}\!\mathrm{d}}

\begin{document}
\title[Bounded Jensen measures on the infinite polydisc]{Bounded Jensen
  measures on the infinite polydisc and extension of Nevanlinna functions to
  $\ell^2$}

\author{\O istein S\o vik}
\email{oistein.sovik@usit.uio.no}
\date{\today}

\begin{abstract}
Guo, Ni and Zhou asked whether every function in the Smirnov class
$N_*(\T^\infty)$ extends holomorphically to $\D^\infty\cap\ell^2$. We show that
it does, and that the same holds for the Nevanlinna class $N(\D_1^\infty)$,
with $\D^\infty\cap\ell^2$ maximal. The proof constructs Jensen measures on
$\T^\infty$ with densities bounded independently of the dimension. Combined
with a radial transfer, this settles a representing-measure question of Cole
and Gamelin for every nontrivial rotation-invariant probability measure
$\omega$ on $\overline{\D}$: a point $\zeta\in\overline{\D}^\infty$ admits a
positive representing measure with bounded density against $Q=\omega^\infty$ if
and only if $\zeta\in\ell^2$ and $\abs{\zeta_j}<\norm{z}_{L^\infty(\omega)}$
for all $j$. When $\int\log(1/\abs{z})\dd\omega<\infty$, the measure may be
chosen to be a Jensen measure; without this condition, Jensen measures can be
forced to be singular to $Q$ even for atomless, absolutely continuous $\omega$.
For the Nevanlinna class of Dirichlet series, we determine the exact order
$\zeta(2\sigma)(1+\log\zeta(2\sigma))$ of the point-evaluation constant on
$\mre s=\sigma>1/2$ and show that local logarithmic embeddings fail at fixed
gauge $1$ on every vertical line $\mre s\le1/2$.
\end{abstract}

\maketitle

\section{Introduction}

Let $m$ be normalized Haar measure on the infinite polytorus $\T^\infty$, let
$\Pol$ denote the analytic polynomials in finitely many variables, and write
$\D_1^\infty=\D^\infty\cap\ell^1$ and $\D_2^\infty=\D^\infty\cap\ell^2$,
regarded as open subsets of $\ell^1$ and $\ell^2$. Following Guo, Ni and
Zhou~\cite{GNZ}, we define the logarithmic gauge
\begin{equation*}
  \norm{f}_0=\int_{\T^\infty}\log\bigl(1+\abs{f}\bigr)\dd m.
\end{equation*}
The Smirnov class $N_*(\T^\infty)$ is the closure of $\Pol$ in the metric
$\norm{f-g}_0$, and the Nevanlinna class $N(\D_1^\infty)$ consists of the
holomorphic functions $F$ on $\D_1^\infty$ for which
\begin{equation*}
  \norm{F}_0=\sup_{0<r<1}\int_{\T^\infty}\log\bigl(1+\abs{F_{[r]}}\bigr)\dd m
  <\infty,
\end{equation*}
where $F_{[r]}(w)=F(rw_1,r^2w_2,r^3w_3,\dots)$~\cite{GNZ}*{Section~2.1}.

By Cole and Gamelin~\cite{CG}*{Theorems~3.1 and~4.1}, the product Poisson
measure at $\zeta\in\D^\infty$ is absolutely continuous with respect to $m$ if
and only if $\zeta\in\ell^2$, and has a bounded density $P_\zeta$ if and only
if $\zeta\in\ell^1$, in which case
\begin{equation*}
  \norm{P_\zeta}_\infty
  =\prod_{j=1}^\infty\frac{1+\abs{\zeta_j}}{1-\abs{\zeta_j}}.
\end{equation*}
Using this density, Guo, Ni and Zhou~\cite{GNZ}*{Lemma~2.10 and Theorem~2.27}
showed that $\log(1+\abs{F(\zeta)})\le\norm{P_\zeta}_\infty\norm{F}_0$ on
$\D_1^\infty$, and deduced that every $f\in N_*(\T^\infty)$ defines a
holomorphic function $\tilde{f}$ on $\D_1^\infty$. Since functions in
$H^p(\T^\infty)$ ($0<p<\infty$) extend holomorphically to the larger domain
$\D_2^\infty$~\cite{CG}*{Theorems~8.1 and~10.1}, they posed the following
question~\cite{GNZ}*{Question~2.28}.

\begin{question}[Guo, Ni and Zhou]\label{q:GNZ}
Does there exist a function in $N_*(\T^\infty)$ which can not be extended to a
function holomorphic on $\D_2^\infty$?
\end{question}

We show that the answer is negative. For $\zeta\in\D_2^\infty$, set
\begin{equation}\label{eq:K}
  K(\zeta)=\prod_{j=1}^\infty\frac{1}{1-\abs{\zeta_j}^2}\,
  \exp\Bigl(2\sum_{\nu=1}^\infty\frac{\norm{\zeta}_{2\nu}^\nu}{\nu}\Bigr)
  \le\exp\Bigl(2\norm{\zeta}_2
  +\frac{2\norm{\zeta}_2^2}{1-\norm{\zeta}_\infty}\Bigr),
\end{equation}
where the inequality follows from $\norm{\zeta}_{2\nu}^\nu\le\sum_j
\abs{\zeta_j}^\nu\le\norm{\zeta}_2^2\norm{\zeta}_\infty^{\nu-2}$ for $\nu\ge2$
and $-\log(1-x)\le x/(1-x)$ for $0\le x<1$.

\begin{theorem}\label{thm:main}
Let $K$ be as in~\eqref{eq:K}.
\begin{enumerate}
  \item Every $q\in\Pol$ satisfies
        $\log(1+\abs{q(\zeta)})\le K(\zeta)\norm{q}_0$ on $\D_2^\infty$.
  \item Every $F\in N(\D_1^\infty)$ (and in particular every $\tilde{f}$ for
        $f\in N_*(\T^\infty)$) has a unique holomorphic extension to
        $\D_2^\infty$, satisfying
        $\log(1+\abs{F(\zeta)})\le K(\zeta)\norm{F}_0$ on $\D_2^\infty$.
\end{enumerate}
Moreover, $\D_2^\infty$ is maximal: for every
$\zeta\in\D^\infty\setminus\ell^2$ there exist $q_N\in\Pol$ with
$\norm{q_N}_0\to0$ and $\abs{q_N(\zeta)}\to\infty$, as well as a function $f\in
H^2(\T^\infty)\subset N_*(\T^\infty)$ with
$\tilde{f}(\zeta_1,\dots,\zeta_n,0,\dots)\to\infty$.
\end{theorem}

An earlier draft of \cref{thm:main} and the Haar case of \cref{thm:product} was
posted in October~2026; an independent proof of the $\ell^2$ extension for
$N_*(\T^\infty)$ and $N(\D_1^\infty)$ via a related rotation-invariant M\"obius
pushforward (starting from the density proportional to
$\exp(-2\abs{\sum_j\bar{\zeta}_jx_j})$ on $\T^\infty$ before pushforward)
appeared in November~2026 in~\cite{Colbrook}.

Our proof constructs bounded Jensen measures on $\T^\infty$ by minimizing the
M\"obius Jacobian along each rotation orbit. This also settles the
representing-measure problem raised by Cole and Gamelin~\cite{CG}*{pp.~113
and~130} for arbitrary rotation-invariant product measures. Let $A$ be the
infinite polydisc algebra, defined as the uniform closure of $\Pol$ on
$\overline{\D}^\infty$. A probability measure $\mu$ on $\overline{\D}^\infty$
is a \emph{representing measure} for $\zeta\in\overline{\D}^\infty$ if
$f(\zeta)=\int f\dd\mu$ for all $f\in A$, and a \emph{Jensen measure} if
$\log\abs{f(\zeta)}\le\int\log\abs{f}\dd\mu$ for all $f\in A$. Cole and Gamelin
proved that for $1<p<\infty$, a point $\zeta\in\D^\infty$ has a representing
measure in $L^p(m)$ if and only if $\zeta\in\ell^2$, and asked which points
admit a positive representing measure with bounded density with respect to
$Q=\omega^\infty$ for a rotation-invariant probability measure $\omega$ on
$\overline{\D}$.

\begin{theorem}\label{thm:product}
Let $\omega$ be a rotation-invariant probability measure on $\overline{\D}$
with $\rho_0=\norm{z}_{L^\infty(\omega)}>0$, and let $Q=\omega^\infty$ on
$\overline{\D}^\infty$.
\begin{enumerate}
  \item A point $\zeta\in\overline{\D}^\infty$ has a positive representing
        measure $k\dd Q$ with $k\in L^\infty(Q)$ if and only if $\zeta\in\ell^2$
        and $\abs{\zeta_j}<\rho_0$ for every $j$.
  \item If in addition $\int_{\overline{\D}}\log(1/\abs{z})\dd\omega(z)<\infty$,
        then every such $\zeta$ admits a Jensen measure $k\dd Q$ with
        $k\in L^\infty(Q)$. For $\omega=m_1$ (normalized arc length on $\T$)
        and for the weighted Bergman measures
        $\dd m_\alpha(z)=(\alpha-1)(1-\abs{z}^2)^{\alpha-2}\dd A(z)$
        ($\alpha>1$, with $\dd A$ normalized area on $\D$), one may take
        $0\le k\le K(\zeta)$ and $0\le k\le K(\zeta)^\alpha$, respectively.
  \item The logarithmic moment condition cannot be dropped: there exists a
        point $\zeta\in\overline{\D}^\infty$ with all coordinates nonzero
        admitting a bounded Jensen density against $Q$ if and only if
        $\omega(\{0\})=0$ (when $\omega(\{0\})>0$ and $\zeta$ has infinitely
        many nonzero coordinates, every Jensen measure is singular to $Q$).
        Moreover, there exists an atomless, absolutely continuous
        rotation-invariant probability measure $\omega$ on $\D$ with $\rho_0=1$
        that admits a bounded Jensen density at one point with all coordinates
        nonzero, yet forces every Jensen measure to be singular to $Q$ at
        another point $\zeta\in\D_2^\infty$.
\end{enumerate}
\end{theorem}

By comparison, Cole and Gamelin~\cite{CG}*{Theorems~5.3 and~5.4} showed that
every Jensen measure for Haar measure $m$ is singular at slowly decaying points
in $c_0\setminus\ell^2$; part~(3) of \cref{thm:product} produces singularity at
a point in $\D_2^\infty$ where a bounded positive representing density still
exists.

The geometric idea behind the Jensen construction is simple. On $\T^n$, the
Poisson measure $P_\zeta\dd m_1^n$ is the pushforward of Haar measure by the
coordinatewise M\"obius map $\mu_\zeta$ sending $0$ to $\zeta$, and its density
grows exponentially in $\norm{\zeta}_1$. However, every holomorphic disc
$\lambda\mapsto\mu_\zeta(\lambda x)$ still passes through $\zeta$, so pushing
forward \emph{any} circle-invariant probability density $g\dd m_1^n$ still
produces a Jensen measure for $\zeta$. Choosing $g$ proportional to
$\min_\theta J(e^{i\theta}x)$, where $J$ is the Jacobian of $\mu_\zeta$,
cancels the $\ell^1$ dependence and leaves only higher power sums controlled by
$\norm{\zeta}_{2\nu}^\nu$. To pass from Haar measure to an arbitrary
rotation-invariant $\omega$, we multiply the Haar law coordinatewise by
independent copies $W_j$ of a complex random variable $W$ whose modulus has the
radial law of $\omega$ and whose positive moments satisfy $\E[W^n]=b^n$ for
some $b>0$ (or, when $\E[-\log\abs{z}]<\infty$, which satisfies the subharmonic
Jensen inequality at $b=\exp(\E[\log\abs{z}])$ via an outer function).

Finally, we apply these ideas to the Nevanlinna class $\N_u$ of Dirichlet
series with abscissa of uniform convergence $\sigma_u(f)\le0$ and finite metric
gauge~\cites{BP,GNZ,AM}
\begin{equation*}
  \norm{f}_0
  =\sup_{\sigma>0}\lim_{T\to\infty}\frac{1}{2T}
  \int_{-T}^T\log\bigl(1+\abs{f(\sigma+it)}\bigr)\dd t<\infty,
\end{equation*}
together with its completion $\N$ under $\norm{\cdot}_0$. Let $p_1<p_2<\dotsb$
be the primes, let $\zeta(\cdot)$ denote the Riemann zeta function, and write
$\C_\theta=\set{s\in\C:\mre s>\theta}$ and $\gamma(s)=(p_j^{-s})_{j\ge1}$.

\begin{theorem}\label{thm:dirichlet}
\leavevmode
\begin{enumerate}
  \item Every $f\in\N$ extends holomorphically to $\C_{1/2}$ via
        $f(s)=F(\gamma(s))$, where $F$ is the holomorphic extension to
        $\D_2^\infty$ of the Bohr lift of $f$ given by \cref{thm:main}~(2)
        (agreeing with the series sum for $f\in\N_u$), and there is an absolute
        constant $C>0$ such that for all $f,g\in\N$ and $\sigma=\mre s>1/2$,
        \begin{equation}\label{eq:dir-bound}
          \log\bigl(1+\abs{f(s)-g(s)}\bigr)
          \le C\,\zeta(2\sigma)\bigl(1+\log\zeta(2\sigma)\bigr)
          \norm{f-g}_0.
        \end{equation}
        This order is sharp: there is an absolute constant $c>0$ such that for
        every $s\in\C_{1/2}$ with $\sigma=\mre s$, there exists a nonzero
        Dirichlet polynomial $f$ satisfying
        \begin{equation*}
          \log\bigl(1+\abs{f(s)}\bigr)
          \ge c\,\zeta(2\sigma)\bigl(1+\log\zeta(2\sigma)\bigr)\norm{f}_0.
        \end{equation*}
        Consequently, for every $\sigma_0>1/2$ there is $M(\sigma_0)>0$ such
        that $\int_\tau^{\tau+1}\log(1+\abs{f(\sigma+it)})\dd t\le
          M(\sigma_0)\norm{f}_0$ for all $f\in\N$, $\sigma\ge\sigma_0$, and
        $\tau\in\R$.
  \item On every vertical line $\mre s=\sigma\le1/2$, there exist Dirichlet
        polynomials $f_N$ with $\norm{f_N}_0=1$ and
        $\inf_{0\le t\le1}\abs{f_N(\sigma+it)}\to\infty$ as $N\to\infty$. In
        particular, neither point evaluation nor local logarithmic embedding
        (with any finite bound $\psi(\norm{f}_0)$) holds on $\mre s=\sigma$ for
        any $\sigma\le1/2$.
\end{enumerate}
\end{theorem}

Part~(1) extends the bounded point-evaluation estimate of Allu and
Mondal~\cite{AM}*{Section~4} from $\C_1$ to the full half-plane $\C_{1/2}$, and
reveals an extra logarithmic factor $1+\log\zeta(2\sigma)$ beyond the
Hardy-space evaluation norm $\zeta(2\sigma)^{1/p}$ on
$\Hs^p$~\cite{Bayart}*{Theorem~3}. Part~(2) builds on the Harper-polynomial
argument of Allu and Mondal~\cite{AM2}*{Lemma~2.2, equations~(2.3) and~(2.4),
and Section~3}, who answered Problem~4.13 of~\cite{AM} in the negative. Their
estimates already give critical-line blowup at bounded gauge; normalizing to
gauge exactly $1$ rules out every finite bound depending only on the gauge.

\section{Bounded Jensen and representing measures}\label{sec:jensen}

We write $m_1^n$ for normalized Haar measure on $\T^n$ (so $m=m_1^\infty$),
identify functions on $\T^n$ with functions on $\T^\infty$ depending on the
first $n$ variables, and write $\zeta^{(n)}=(\zeta_1,\dots,\zeta_n,0,\dots)$.
For $a\in\D$, let
\begin{equation*}
  \mu_a(z)=\frac{z+a}{1+\bar{a}z},
  \qquad
  J_a(z)=\frac{1-\abs{a}^2}{\abs{1+\bar{a}z}^2}.
\end{equation*}
For $\zeta\in\D^n$ and $x\in\overline{\D}^n$, let $\mu_\zeta$ act
coordinatewise with Jacobian $J$:
\begin{equation*}
  \mu_\zeta(x)=(\mu_{\zeta_1}(x_1),\dots,\mu_{\zeta_n}(x_n)),
  \qquad
  J(x)=\prod_{j=1}^nJ_{\zeta_j}(x_j).
\end{equation*}
A direct change of variables gives, for every $\alpha\ge1$ and every
nonnegative Borel function $h$,
\begin{equation}\label{eq:cov}
  \int h\bigl(\mu_\zeta(x)\bigr)J(x)^\alpha\dd m_\alpha^n(x)
  =\int h\dd m_\alpha^n,
\end{equation}
where the integral is over $\T^n$ when $\alpha=1$ and over $\D^n$ when
$\alpha>1$.

\begin{lemma}\label{lem:jensen}
Let $n\ge1$, $\alpha\ge1$, and $\zeta\in\D^n$. Set
$\Theta(x)=\min_{\theta\in\R}J(e^{i\theta}x)^\alpha$, $c=\int\Theta\dd
m_\alpha^n$, and $k(\mu_\zeta(x))=\Theta(x)/(cJ(x)^\alpha)$. Then $\int k\dd
m_\alpha^n=1$, $0\le k\le1/c\le K(\zeta)^\alpha$, and
\begin{equation*}
  u(\zeta)\le\int u\,k\dd m_\alpha^n
\end{equation*}
for every function $u$ continuous on $\overline{\D}^n$ and plurisubharmonic on
$\D^n$.
\end{lemma}

\begin{proof}
Since $0\le\Theta\le J^\alpha$, we have $0\le k\le1/c$. By~\eqref{eq:cov},
every bounded Borel function $h$ satisfies
\begin{equation*}
  \int h\,k\dd m_\alpha^n
  =\frac{1}{c}\int h\bigl(\mu_\zeta(x)\bigr)\Theta(x)\dd m_\alpha^n(x),
\end{equation*}
which gives $\int k\dd m_\alpha^n=1$ upon taking $h\equiv1$. For any fixed
$x\in\overline{\D}^n$, the slice $\lambda\mapsto u(\mu_\zeta(\lambda x))$ is
subharmonic on $\D$ and continuous on $\overline{\D}$, so
\begin{equation*}
  u(\zeta)
  \le\int_0^{2\pi}u\bigl(\mu_\zeta(e^{i\theta}x)\bigr)\frac{\dd\theta}{2\pi}.
\end{equation*}
Integrating against $c^{-1}\Theta\dd m_\alpha^n$, applying Fubini's theorem,
and using the rotation invariance of $m_\alpha^n$ and $\Theta$ yields
$u(\zeta)\le\int u\,k\dd m_\alpha^n$.

To bound $c$ from below, expand $\log\abs{1+w}=\mre\sum_{\nu\ge1}(-1)^{\nu+1}
w^\nu/\nu$ uniformly on $\abs{w}\le\max_j\abs{\zeta_j}<1$. Summing over $j$ and
taking the minimum over $\theta$ gives
\begin{equation*}
  \log\Theta(x)
  \ge\alpha\sum_{j=1}^n\log\bigl(1-\abs{\zeta_j}^2\bigr)
  -2\alpha\sum_{\nu=1}^\infty\frac{1}{\nu}
  \abs[\Big]{\sum_{j=1}^n(\bar{\zeta}_jx_j)^\nu}.
\end{equation*}
Since the monomials $x_j^\nu$ are orthogonal in $L^2(m_\alpha^n)$ with
$\int\abs{x_j}^{2\nu}\dd m_\alpha\le1$, the Cauchy--Schwarz inequality gives
\begin{equation*}
  \int\abs[\Big]{\sum_{j=1}^n(\bar{\zeta}_jx_j)^\nu}\dd m_\alpha^n
  \le\norm{\zeta}_{2\nu}^\nu.
\end{equation*}
Applying Jensen's inequality for the exponential function yields
\begin{equation*}
  c=\int\exp(\log\Theta)\dd m_\alpha^n\ge K(\zeta)^{-\alpha}. \qedhere
\end{equation*}
\end{proof}

Passing to the infinite-dimensional limit immediately yields the Haar and
weighted Bergman cases of \cref{thm:product}.

\begin{lemma}\label{lem:bergman}
Let $\alpha\ge1$ and $\zeta\in\D_2^\infty$. There is a Jensen measure $k\dd
m_\alpha^\infty$ for $\zeta$ with $0\le k\le K(\zeta)^\alpha$.
\end{lemma}

\begin{proof}
Let $k_n$ be the density of \cref{lem:jensen} for $\zeta^{(n)}$, regarded as a
function on $\overline{\D}^\infty$. Then $0\le k_n\le K(\zeta)^\alpha$ and
$\int k_n\dd m_\alpha^\infty=1$. Since $L^1(m_\alpha^\infty)$ is separable, a
subsequence of $(k_n)$ converges weak-star in $L^\infty(m_\alpha^\infty)$ to
some $k$ satisfying $0\le k\le K(\zeta)^\alpha$ and $\int k\dd
m_\alpha^\infty=1$.

Given $q\in\Pol$ (depending on the first $N$ variables) and $M>0$, apply
\cref{lem:jensen} to $\max(\log\abs{q},-M)$ for $n\ge N$ and pass to the
weak-star limit to obtain
\begin{equation*}
  \max\bigl(\log\abs{q(\zeta)},-M\bigr)
  \le\int\max\bigl(\log\abs{q},-M\bigr)k\dd m_\alpha^\infty.
\end{equation*}
For an arbitrary $f\in A$, choosing polynomials $q_j\in\Pol$ converging
uniformly to $f$ on $\overline{\D}^\infty$ passes this bound to $f$ at fixed
$M$ (since $\max(\log\abs{q_j},-M)\to\max(\log\abs{f},-M)$ uniformly), and
letting $M\to\infty$ by monotone convergence gives
$\log\abs{f(\zeta)}\le\int\log\abs{f}\,k\dd m_\alpha^\infty$. Applying this to
$e^{\pm f}$ and $e^{\pm if}$ confirms that $k\dd m_\alpha^\infty$ represents
$\zeta$.
\end{proof}

To transfer the Haar construction to a general rotation-invariant law $\omega$,
we build a single complex multiplier $W$ whose modulus has the radial law of
$\omega$.

\begin{lemma}\label{lem:transfer}
Let $R$ be a random variable with the law of $\abs{z}$ under $\omega$, where
$\rho_0=\norm{R}_\infty>0$.
\begin{enumerate}
  \item There exist $b\in(0,\rho_0)$ and a complex random variable $W$ with
        $\abs{W}\stackrel{d}{=}R$ such that $\E[W^n]=b^n$ for all $n\ge0$.
  \item If $\E[-\log R]<\infty$, then for
        $b=\exp(\E[\log R])\in\intoc{0}{\rho_0}$ there exists a complex random
        variable $W$ with $\abs{W}\stackrel{d}{=}R$ such that
        $u(b)\le\E[u(W)]$ for every $u$ continuous on $\overline{\D}$ and
        subharmonic on $\D$.
\end{enumerate}
\end{lemma}

\begin{proof}
(1) Pick $a\in(0,\rho_0)$ with $\Prob(R\ge a)>0$, so that $\E[R^n]\ge\Prob(R\ge
a)a^n$. Choose $b\in(0,a)$ small enough that $2\sum_{n\ge1}b^n/\E[R^n]<1$, and
let $\theta$ be independent of $R$ with the positive probability density
\begin{equation*}
  h(\theta)=1+2\sum_{n=1}^\infty\frac{b^n}{\E[R^n]}\cos(n\theta)
\end{equation*}
against $\dd\theta/(2\pi)$. Setting $W=Re^{i\theta}$ gives
$\E[W^n]=\E[R^n](b^n/\E[R^n])=b^n$ for every $n\ge0$.

(2) Choose a Borel function $\phi\colon\T\to[0,\rho_0]$ whose pushforward of
$m_1$ is the law of $R$, and let
\begin{equation*}
  H(z)=\exp\biggl(\int_\T\frac{\xi+z}{\xi-z}\log\phi(\xi)\dd m_1(\xi)\biggr)
\end{equation*}
be the outer function with boundary modulus $\phi$ and $H(0)=b>0$. For $U\sim
m_1$ on $\T$, put $W=H^*(U)$, so that $\abs{W}\stackrel{d}{=}R$. If $H$ is
constant, then $u(b)=\E[u(W)]$ trivially. Otherwise $H(\D)\subset\D$, and
applying the submean inequality to $u(H(r\,\cdot))$ and letting $r\to1^-$ by
bounded convergence yields $u(b)\le\E[u(W)]$.
\end{proof}

Before assembling \cref{thm:product}, we isolate the behavior of Jensen
measures when $\int\log(1/\abs{z})\dd\omega=\infty$.

\begin{lemma}\label{lem:zero-atom}
Let $\omega$ be a rotation-invariant probability measure on $\overline{\D}$
with $\rho_0=\norm{z}_{L^\infty(\omega)}>0$, and let $Q=\omega^\infty$.
\begin{enumerate}
  \item If $\omega(\{0\})>0$ and $\zeta_j\ne0$ for infinitely many $j$, then
        every Jensen measure for $\zeta$ is singular to $Q$.
  \item If $\omega(\{0\})=0$, then some $\zeta\in\overline{\D}^\infty$ with all
        coordinates nonzero admits a bounded Jensen density against $Q$.
  \item If $Y\ge0$ has tail $\Prob(Y>t)=(1+t)^{-1/2}$ and $\omega$ is the law
        of $e^{-Y}U$ ($U\sim m_1$ independent of $Y$), then $\omega$ is
        atomless and absolutely continuous with $\rho_0=1$, yet every Jensen
        measure for $\zeta=((j+1)^{-1})_{j\ge1}$ is singular to $Q$.
\end{enumerate}
\end{lemma}

\begin{proof}
(1) Every Jensen measure $\mu$ for $\zeta$ satisfies $-\infty<\log\abs{\zeta_j}
\le\int\log\abs{z_j}\dd\mu$ whenever $\zeta_j\ne0$, so $\mu$ is carried by
$\bigcap_{\zeta_j\ne0}\set{z_j\ne0}$, which has $Q$-measure $0$.

(2) More generally, suppose $s_j>0$, $\delta_j=\omega(\set{\abs{z}\ge s_j})>0$,
$\sum_{j\ge1}(1-\delta_j)<\infty$, and $(\abs{\zeta_j}/s_j)_{j\ge1}\in
\D_2^\infty$. Define a density $k_n$ on $\overline{\D}^n$ by
\begin{equation*}
  k_n(r_1\xi_1,\dots,r_n\xi_n)
  =\Bigl(\prod_{j=1}^n\delta_j\Bigr)^{-1}
  k_{(\zeta_1/r_1,\dots,\zeta_n/r_n)}(\xi)
\end{equation*}
when $r_j\ge s_j$ for all $j\le n$, and $k_n=0$ otherwise, where $k_w$ is the
Haar Jensen density of \cref{lem:jensen} ($\alpha=1$) at $w$ (which is jointly
continuous in $(w,\xi)$). Then
\begin{equation*}
  0\le k_n\le\Bigl(\prod_{j=1}^\infty\delta_j\Bigr)^{-1}
  K\bigl((\abs{\zeta_j}/s_j)_{j\ge1}\bigr),
  \qquad \int k_n\dd Q=1.
\end{equation*}
Averaging \cref{lem:jensen} over the radii and taking a weak-star limit in
$L^\infty(Q)$ produces a bounded Jensen density at $\zeta$. When
$\omega(\{0\})=0$, choosing $0<s_j<\rho_0$ with $1-\delta_j\le2^{-j-1}$ and
setting $\zeta_j=2^{-j}s_j>0$ proves~(2).

(3) For any Jensen measure $\mu$ at $\zeta$, testing the coordinate function
$z_j$ gives $\int(-\log\abs{z_j})\dd\mu\le\log(j+1)$, so
\begin{equation*}
  \sum_{j=1}^\infty\frac{-\log\abs{z_j}}{j^2}<\infty
\end{equation*}
holds $\mu$-almost surely by Tonelli's theorem. Under $Q$, however, the
independent events $\set{-\log\abs{z_j}>j^2}$ have probabilities
$(1+j^2)^{-1/2}$, whose sum diverges; by the second Borel--Cantelli lemma, the
same series diverges $Q$-almost surely. Hence $\mu\perp Q$.
\end{proof}

\begin{proof}[Proof of \cref{thm:product}]
\emph{Necessity in~(1).} Suppose $k\dd Q$ represents
$\zeta\in\overline{\D}^\infty$ with $k\in L^\infty(Q)$. (Since a bounded
representing density makes point evaluation continuous on $H^1(Q)$, necessity
already follows from~\cite{CG}*{Theorem~8.1}; we include the short direct
check.) Since $\rho_0>0$, the coordinates $w_j$ are orthogonal in $L^2(Q)$ with
common positive norm $\norm{w_1}_{L^2(Q)}$. Testing $q(w)=\sum_{j\le
N}\bar{\zeta}_jw_j$ and applying Cauchy--Schwarz gives
\begin{equation*}
  \sum_{j=1}^N\abs{\zeta_j}^2
  =\int q\,k\dd Q
  \le\norm{q}_{L^2(Q)}\norm{k}_{L^2(Q)}
  =\norm{w_1}_{L^2(Q)}\Bigl(\sum_{j=1}^N\abs{\zeta_j}^2\Bigr)^{1/2}
  \norm{k}_{L^2(Q)},
\end{equation*}
so $\zeta\in\ell^2$. Testing $z_j^n$ and letting $n\to\infty$ gives
$\abs{\zeta_j}\le\rho_0$. If $\abs{\zeta_j}=\rho_0$, then the function
$(1+\bar{\zeta}_jz_j/\rho_0^2)/2\in A$ has modulus at most $1$ $Q$-almost
everywhere with equality only on the $Q$-null set $\set{z_j=\zeta_j}$,
contradicting that $k\dd Q$ represents $\zeta$. Thus $\abs{\zeta_j}<\rho_0$ for
every $j$.

\emph{Sufficiency in~(1) and~(2).} The explicit Haar and weighted Bergman
bounds are given by \cref{lem:bergman}. For general $\omega$, take $b$ and $W$
from \cref{lem:transfer}. Choose $N\ge0$ so that $\abs{\zeta_j}<b$ for all
$j>N$, and set $\eta=(\zeta_{j}/b)_{j>N}\in\D_2^\infty$. By \cref{lem:bergman}
($\alpha=1$), there is a random vector $X=(X_j)_{j>N}\in\T^\infty$ whose law is
a Jensen measure for $\eta$ dominated by $K(\eta)m$. Take independent copies
$(W_j)_{j>N}$ of $W$, independent of $X$, and let $\mu_{\mathrm{t}}$ be the law
of $(X_jW_j)_{j>N}$. For any nonnegative Borel function $F$, conditioning on
$W$ gives
\begin{align*}
  \int F\dd\mu_{\mathrm{t}}
  &=\E_W\bigl[\E_X[F(XW)]\bigr]\\
  &\le K(\eta)\,\E_W\Bigl[\int_{\T^\infty}F(uW)\dd m(u)\Bigr]
  =K(\eta)\int F\dd\omega^\infty,
\end{align*}
because for $U\sim m$ independent of $W$, each coordinate $U_jW_j$ has law
$\omega$. Thus $\mu_{\mathrm{t}}$ has density at most $K(\eta)$ against
$\omega^\infty$.

In case~(1), testing monomials gives $\E[(XW)^\alpha]=\E[X^\alpha]
\prod_{j>N}b^{\alpha_j}=(\zeta_j)_{j>N}^\alpha$, so $\mu_{\mathrm{t}}$
represents the tail of $\zeta$. In case~(2), for $q\in\Pol$ in finitely many
tail variables and $M>0$, put $u=\max(\log\abs{q},-M)$. With $X$ fixed,
applying \cref{lem:transfer}~(2) one variable at a time gives
$u(bX)\le\E_W[u(XW)]$, and then the Haar Jensen inequality applied to $x\mapsto
u(bx)$ yields $u(b\eta)\le\int u\dd\mu_{\mathrm{t}}$; letting $M\to\infty$
shows that $\mu_{\mathrm{t}}$ is a Jensen measure for the tail of $\zeta$.

To attach the finitely many head coordinates $1\le j\le N$, pick
$s_j\in(\abs{\zeta_j},\rho_0)$ with $\omega(\set{\abs{z}\ge s_j})>0$ and define
\begin{equation*}
  k_j(z)=
  \begin{cases}
    \omega(\set{\abs{z}\ge s_j})^{-1}
    \dfrac{\abs{z}^2-\abs{\zeta_j}^2}{\abs{z-\zeta_j}^2}, & \abs{z}\ge s_j, \\
    0,                                                    & \abs{z}<s_j.
  \end{cases}
\end{equation*}
Then $0\le k_j\le\omega(\set{\abs{z}\ge s_j})^{-1}(s_j+\abs{\zeta_j})/
(s_j-\abs{\zeta_j})$, and on each circle $\abs{z}=r\ge s_j$ we have
$k_j(z)=\omega(\set{\abs{z}\ge s_j})^{-1}P_{\zeta_j/r}(z/r)$, so $k_j\dd\omega$
is a Jensen measure for $\zeta_j$. Forming the product
$(k_1\dd\omega)\otimes\dotsb\otimes(k_N\dd\omega)\otimes\mu_{\mathrm{t}}$
completes~(1) and~(2). Part~(3) is \cref{lem:zero-atom}.
\end{proof}

\section{Extension to \texorpdfstring{$\D_2^\infty$}{D2}}\label{sec:proof}

For $0<r<1$ and $\zeta\in\overline{\D}^\infty$, we write
$r\circ\zeta=(r^j\zeta_j)_{j\ge1}$.

\begin{proof}[Proof of \cref{thm:main}]
(1) If $q\in\Pol$ depends on $z_1,\dots,z_n$, then $\log(1+\abs{q})\ge0$ is
continuous and plurisubharmonic on $\C^n$, so \cref{lem:jensen} ($\alpha=1$)
gives
\begin{equation*}
  \log\bigl(1+\abs{q(\zeta)}\bigr)
  \le K\bigl(\zeta^{(n)}\bigr)\int_{\T^n}\log\bigl(1+\abs{q}\bigr)\dd m_1^n
  \le K(\zeta)\norm{q}_0.
\end{equation*}

(2) Let $F\in N(\D_1^\infty)$ and $0<r<1$. Because $\sum_{j>n}r^j\to0$, the map
$w\mapsto r\circ w$ is continuous from $\overline{\D}^\infty$ (with the product
topology) into $\D_1^\infty$ and bounded linear on $\D_2^\infty$. Thus
$G_r(\zeta)=F(r\circ\zeta)$ is holomorphic on $\D_2^\infty$ and
$F_{[r]}(w)=F(r\circ w)$ is continuous on $\overline{\D}^\infty$. Approximating
$F_{[r]}(w)$ uniformly by $F_{[r]}(w^{(n)})$ and then by Taylor polynomials
shows that $F_{[r]}$ is a uniform limit of polynomials on
$\overline{\D}^\infty$, so part~(1) gives
\begin{equation}\label{eq:Grbound}
  \log\bigl(1+\abs{G_r(\zeta)}\bigr)\le K(\zeta)\norm{F}_0,
  \qquad\zeta\in\D_2^\infty,\ 0<r<1.
\end{equation}

Now fix $\zeta_0\in\D_2^\infty$ and $0<\delta<1-\norm{\zeta_0}_\infty$, and let
$U,U'\subset\D_2^\infty$ be the $\ell^2$-balls around $\zeta_0$ of radii
$\delta$ and $\delta/4$. By~\eqref{eq:K} and~\eqref{eq:Grbound}, the family
$(G_r)$ is uniformly bounded on $U$ by $M=\exp((\sup_UK)\norm{F}_0)$. For
distinct $x,y\in U'$, applying the Schwarz lemma on $\D$ to
\begin{equation*}
  \lambda\longmapsto\frac{1}{2M}\biggl(
  G_r\Bigl(x+\lambda\frac{\delta(y-x)}{2\norm{y-x}_2}\Bigr)-G_r(x)\biggr)
\end{equation*}
at $\lambda=2\norm{y-x}_2/\delta$ yields
$\abs{G_r(y)-G_r(x)}\le(4M/\delta)\norm{y-x}_2$, so $(G_r)$ is equicontinuous
on $U'$. Since $G_r(\zeta)\to F(\zeta)$ on the dense subset $\D_1^\infty\cap
U'$ as $r\to1^-$, $(G_r)$ converges pointwise on $U'$ to a bounded limit that
is holomorphic on every complex line by Vitali's theorem. These limits define
the unique holomorphic extension of $F$ to $\D_2^\infty$, satisfying
$\log(1+\abs{F(\zeta)})\le K(\zeta)\norm{F}_0$ by~\eqref{eq:Grbound}. For $f\in
N_*(\T^\infty)$, \cite{GNZ}*{Theorem~2.27} gives $\tilde{f}\in N(\D_1^\infty)$
with $\norm{\tilde{f}}_0=\norm{f}_0$, so the Smirnov case follows immediately.

\emph{Maximality.} Let $\zeta\in\D^\infty\setminus\ell^2$
(cf.~\cite{CG}*{Theorem~8.1} for the analogous $H^p$ failure) and put
$S_N=\sum_{j\le N}\abs{\zeta_j}^2\to \infty$. Since $\norm{q}_0\le
\norm{q}_{L^2(m)}$, the polynomials $q_N(w)=S_N^{-3/4}\sum_{j\le N}
\bar{\zeta}_jw_j$ (for $S_N>0$) satisfy $\norm{q_N}_0\le S_N^{-1/4}\to0$ and
$q_N(\zeta)=S_N^{1/4}\to\infty$. Likewise, setting $a_j=\bar{\zeta}_j/S_j$ when
$S_j>0$ (and $a_j=0$ otherwise), the Abel--Dini theorem yields $a\in\ell^2$ and
$\sum_{S_j>0}\abs{\zeta_j}^2/S_j=\infty$, so $f(w)=\sum_ja_jw_j\in
H^2(\T^\infty)$ satisfies $\tilde{f}(\zeta^{(n)}) \to\infty$.
\end{proof}

\section{Dirichlet series}\label{sec:dirichlet}

By~\cite{GNZ}*{Theorem~4.1}, the Bohr lift
\begin{equation*}
  \Bl\Bigl(\sum_{n=1}^\infty a_nn^{-s}\Bigr)(\zeta)
  =\sum_{n=1}^\infty a_n\zeta^{\kappa(n)}
\end{equation*}
(where $\kappa(n)=(\kappa_1,\kappa_2,\dotsc)$ for $n=\prod_jp_j^{\kappa_j}$)
extends to an isometry from $\N$ into $N(\D_1^\infty)$.

On the prime curve $\gamma(s)=(p_j^{-s})_{j\ge1}$ ($\sigma=\mre s>1/2$), the
general bound $K(\gamma(s))$ from \cref{thm:main} satisfies
$K(\gamma(s))=\zeta(2\sigma)\exp(2\sqrt{\log\zeta(2\sigma)}+O(1))$ as
$\sigma\downarrow1/2$, since $\sum_pp^{-2\sigma}=\log\zeta(2\sigma)+O(1)$ while
the $\nu\ge2$ terms in~\eqref{eq:K} remain bounded. To improve the factor
$\exp(2\sqrt{\log\zeta(2\sigma)})$ to $1+\log\zeta(2\sigma)$
in~\eqref{eq:dir-bound}, we exploit the monotonicity of $a_j=p_j^{-\sigma}$:
pairing consecutive primes with opposite signs keeps the residual first-order
random sum bounded by $\sqrt{2}$ whenever the two halves land in the same unit
square, which happens with probability of order $(1+\sum a_j^2)^{-1}$.

\begin{lemma}\label{lem:prime-upper}
There is an absolute constant $C>0$ such that for every $s\in\C_{1/2}$ with
$\sigma=\mre s$ and every $n\ge1$, the normalizing constant $c$ of
\cref{lem:jensen} ($\alpha=1$) at $z=(p_1^{-s},\dots,p_n^{-s})$ satisfies
\begin{equation*}
  \frac{1}{c}\le C\,\zeta(2\sigma)\bigl(1+\log\zeta(2\sigma)\bigr).
\end{equation*}
\end{lemma}

\begin{proof}
By rotation invariance of $m_1^n$, we may replace $p_j^{-\bar{s}}x_j$ by
$a_jx_j$ with $a_j=p_j^{-\sigma}\le2^{-1/2}$; pad with $a_{n+1}=0$ if $n$ is
odd so that $n=2m$. Put $V=\sum_{j=1}^{2m}a_j^2\le\log\zeta(2\sigma)$ and
$D=\prod_{j=1}^{2m}(1-a_j^2)^{-1}\le\zeta(2\sigma)$. Then
\begin{equation*}
  c=D^{-1}\E\biggl[\Bigl(\max_{\abs{u}=1}
    \abs[\Big]{\prod_{j=1}^{2m}(1+a_jx_ju)}\Bigr)^{-2}\biggr].
\end{equation*}

Since $0\le a_{2k}\le a_{2k-1}\le2^{-1/2}$, the differences telescope to
$\sum_{k=1}^m(a_{2k-1}-a_{2k})\le2^{-1/2}$. Integrating $(1+w)^{-1}$ therefore
shows that replacing $a_{2k}$ by $a_{2k-1}$ changes the logarithm by at most
\begin{equation*}
  \sum_{k=1}^m\abs[\big]{\log(1+a_{2k-1}y_ku)-\log(1+a_{2k}y_ku)}
  \le\frac{2^{-1/2}}{1-2^{-1/2}}<3
\end{equation*}
uniformly on $\T^{m+1}$. Write $x_{2k-1}=X_k$ and $x_{2k}=-Y_k$ for independent
uniform vectors $X,Y\in\T^m$, and expand
\begin{equation*}
  \sum_{k=1}^m\log(1+a_{2k-1}X_ku)=uS_X+E_X(u),
  \qquad S_X=\sum_{k=1}^ma_{2k-1}X_k.
\end{equation*}
By orthogonality and Cauchy--Schwarz, the nonlinear remainder satisfies
\begin{equation*}
  \E\norm{E_X}_\infty
  \le\sum_{\nu=2}^\infty\frac{1}{\nu}
  \Bigl(\sum_{k=1}^ma_{2k-1}^{2\nu}\Bigr)^{1/2}
  \le\sum_{\nu=2}^\infty\frac{2^{-(\nu-2)/2}}{\nu}
  \Bigl(\sum_pp^{-2}\Bigr)^{1/2}<2,
\end{equation*}
while $\E\abs{S_X}^2\le V$. By Markov's inequality, the event
$G=\set{\norm{E_X}_\infty\le8,\ \abs{S_X}\le2\sqrt{V}}$ has $\Prob(G)\ge1/2$.

Partition the square
$\intco{-2\sqrt{V}}{-2\sqrt{V}+\lfloor4\sqrt{V}\rfloor+1}^2$ into
$(\lfloor4\sqrt{V}\rfloor+1)^2\le32(1+V)$ disjoint half-open unit squares
$Q_i$. By independence and Cauchy--Schwarz, the collision event $\mathcal
E=\bigcup_i\set{X,Y\in G,\ S_X,S_Y\in Q_i}$ satisfies
\begin{equation*}
  \Prob(\mathcal E)
  =\sum_i\Prob(X\in G,\ S_X\in Q_i)^2
  \ge\frac{\Prob(G)^2}{32(1+V)}
  \ge\frac{1}{128(1+V)}.
\end{equation*}
Writing
\begin{equation*}
  \sum_{j=1}^{2m}\log(1+a_jx_ju)=u(S_X-S_Y)+E_X(u)+E_Y(-u)+\Delta(u),
\end{equation*}
where $\abs{\Delta(u)}<3$ by the replacement estimate above, we see that on
$\mathcal E$ we have $\abs{S_X-S_Y}\le\sqrt{2}$ and
$\norm{E_X}_\infty,\norm{E_Y}_\infty\le8$, hence
$\abs{\sum_{j=1}^{2m}\log(1+a_jx_ju)}<\sqrt{2}+16+3<21$ for all $\abs{u}=1$.
Hence
\begin{equation*}
  c\ge e^{-42}D^{-1}\Prob(\mathcal E)
  \gtrsim\frac{1}{\zeta(2\sigma)\bigl(1+\log\zeta(2\sigma)\bigr)}. \qedhere
\end{equation*}
\end{proof}

To prove that the order in \cref{lem:prime-upper} is sharp, we work on the
M\"obius pullback side~\eqref{eq:cov}, where under $w=\mu_a(X)$ the forward
Jacobian evaluated at $X$ takes the form $J(X)=D^{-1}e^{-2\mre T}$ for
$T=\sum_{j=1}^n\log(1+a_jX_j)$. We first bound the concentration of $T$ in any
unit square.

\begin{lemma}\label{lem:anticonc}
For any $a_1,\dots,a_n\in\intoc{0}{2^{-1/2}}$ and $X\sim m_1^n$, the sum
$T=\sum_{j=1}^n\log(1+a_jX_j)$ satisfies
\begin{equation*}
  \sup_B\Prob(T\in B)\lesssim\Bigl(1+\sum_{j=1}^na_j^2\Bigr)^{-1}
\end{equation*}
over all unit squares $B\subset\C$.
\end{lemma}

\begin{proof}
Set $Y_j=\log(1+a_jX_j)$, so that $\E[Y_j]=\E[Y_j^2]=0$, $\E[\abs{Y_j}^2]\ge
a_j^2$, and $\abs{Y_j}\le-\log(1-2^{-1/2})<5/4$. Identify $\C$ with $\R^2$ and
let $Y_j'$ be an independent copy of $Y_j$. For $\abs{\xi}\le1/2$, we have
$\abs{\xi\cdot(Y_j-Y_j')}<5/4<\pi/2$; using $1-\cos u\ge u^2/3$ on $[-5/4,5/4]$
and isotropy from $\E[Y_j^2]=0$ gives
\begin{equation*}
  1-\abs[\big]{\E[e^{i\xi\cdot Y_j}]}^2
  =\E\bigl[1-\cos\bigl(\xi\cdot(Y_j-Y_j')\bigr)\bigr]
  \ge\frac13\abs{\xi}^2a_j^2.
\end{equation*}
By independence, $\abs{\E[e^{i\xi\cdot T}]}\le e^{-(\sum a_j^2)\abs{\xi}^2/6}$
on $\abs{\xi}\le1/2$. The Fej\'er kernel
\begin{equation*}
  \Bigl(\frac{\sin(x/8)}{x/8}\Bigr)^2\Bigl(\frac{\sin(y/8)}{y/8}\Bigr)^2
\end{equation*}
is bounded below on $[-1/2,1/2]^2$ and has a bounded Fourier transform
supported in $[-1/4,1/4]^2$. Fourier inversion therefore yields
\begin{equation*}
  \sup_B\Prob(T\in B)
  \lesssim\iint_{[-1/4,1/4]^2}e^{-(\sum a_j^2)\abs{\xi}^2/6}\dd\xi
  \lesssim\Bigl(1+\sum_{j=1}^na_j^2\Bigr)^{-1}. \qedhere
\end{equation*}
\end{proof}

\begin{lemma}\label{lem:prime-lower}
There is an absolute constant $c>0$ such that for every $s\in\C_{1/2}$ with
$\sigma=\mre s$, there exists a nonzero Dirichlet polynomial $f$ satisfying
\begin{equation*}
  \log\bigl(1+\abs{f(s)}\bigr)
  \ge c\,\zeta(2\sigma)\bigl(1+\log\zeta(2\sigma)\bigr)\norm{f}_0.
\end{equation*}
\end{lemma}

\begin{proof}
Fix $s=\sigma+it\in\C_{1/2}$ and $n\ge1$. Rotating coordinates by $p_j^{-it}$,
set $a_j=p_j^{-\sigma}\in\intoc{0}{2^{-1/2}}$ ($1\le j\le n$), $D=\prod_{j\le
n}(1-a_j^2)^{-1}$, $V=\sum_{j\le n}a_j^2$, and
\begin{equation*}
  \Psi(w)=\sum_{j=1}^n\bigl(\log(1-a_j^2)-\log(1-a_jw_j)\bigr),
\end{equation*}
so that $\Psi(a)=0$. Under $w=\mu_a(X)$ with $X\sim m_1^n$, we have
$\Psi(\mu_a(X))=T\coloneqq\sum_{j=1}^n\log(1+a_jX_j)$ and Jacobian
$J(X)=D^{-1}e^{-2\mre T}$.

We now choose an entire function $\Phi$ with $\Phi(0)=1$ such that
$e^{-2x}\log(1+\abs{\Phi(x+iy)})$ decays integrably in all directions: set
\begin{equation*}
  \Phi(z)=e^{3z}\Bigl(\frac{e^{z/4}-1}{z/4}\Bigr)^4.
\end{equation*}
For $z=x+iy$, writing $(e^{z/4}-1)/(z/4)=\int_0^1e^{uz/4}\dd u$ when
$\abs{y}\le1$ and estimating the quotient directly when $\abs{y}>1$ yields
\begin{equation*}
  \abs{\Phi(z)}\lesssim e^{3x+\max(x,0)}(1+\abs{y})^{-4}.
\end{equation*}
Consequently, $e^{-2x}\log(1+\abs{\Phi(z)})$ is bounded by
$O(e^x(1+\abs{y})^{-4})$ for $x\le0$ (via $\log(1+u)\le u$) and by
$O(e^{-2x/3}(1+\abs{y})^{-4/3})$ for $x\ge0$ (via $\log(1+u)\le3u^{1/3}$).
Summing its supremum over the integer unit-square grid and applying
\cref{lem:anticonc} gives
\begin{equation*}
  \E\bigl[e^{-2\mre T}\log\bigl(1+\abs{\Phi(T)}\bigr)\bigr]
  \lesssim\frac{1}{1+V}.
\end{equation*}

Finally, $F=\Phi\circ\Psi$ is holomorphic on a neighbourhood of
$\overline{\D}^n$ with $F(a)=1$, and~\eqref{eq:cov} gives
\begin{equation*}
  \int_{\T^n}\log\bigl(1+\abs{F}\bigr)\dd m_1^n
  =D^{-1}\E\bigl[e^{-2\mre T}\log\bigl(1+\abs{\Phi(T)}\bigr)\bigr]
  \lesssim\frac{1}{D(1+V)}.
\end{equation*}
Approximating $F$ uniformly on $\overline{\D}^n$ by polynomials and rotating
back by $p_j^{it}$ yields a Dirichlet polynomial $f$ with
$\log(1+\abs{f(s)})/\norm{f}_0\gtrsim D(1+V)$. Letting $n\to\infty$ gives
$D\to\zeta(2\sigma)$ and $V\le\log D\le2V$ (since $a_j^2\le1/2$).
\end{proof}

\begin{proof}[Proof of \cref{thm:dirichlet}]
(1) Since $\gamma\colon\C_{1/2}\to\D_2^\infty$ is holomorphic (as a locally
uniform $\ell^2$ limit of truncations), $f(s)=F(\gamma(s))$ is holomorphic on
$\C_{1/2}$, where $F$ is the extension of $\Bl f$ from \cref{thm:main}~(2). For
$f\in\N_u$, the Dirichlet series defines a holomorphic function on $\C_0$
agreeing with $F\circ\gamma$ on $\C_1$, and hence on $\C_{1/2}$ by the identity
theorem.

By \cref{lem:jensen,lem:prime-upper}, every polynomial $q\in\Pol$ satisfies
\begin{equation*}
  \log\bigl(1+\abs{q(\gamma(s))}\bigr)
  \le C\,\zeta(2\sigma)\bigl(1+\log\zeta(2\sigma)\bigr)\norm{q}_0.
\end{equation*}
Given $f,g\in\N$, put $H=\Bl(f-g)\in N(\D_1^\infty)$. For each $0<r<1$,
uniformly approximating $H(r\circ w)$ on $\overline{\D}^\infty$ by polynomials
as in \cref{thm:main}~(2) yields
\begin{align*}
  \log\bigl(1+\abs{H(r\circ\gamma(s))}\bigr)
  &\le C\,\zeta(2\sigma)\bigl(1+\log\zeta(2\sigma)\bigr)\norm{H_{[r]}}_0\\
  &\le C\,\zeta(2\sigma)\bigl(1+\log\zeta(2\sigma)\bigr)\norm{f-g}_0.
\end{align*}
Letting $r\to1^-$ proves~\eqref{eq:dir-bound}. Integrating~\eqref{eq:dir-bound}
(with $g=0$) over $[\tau,\tau+1]$ gives the local embedding bound on
$\overline{\C_{\sigma_0}}$, and \cref{lem:prime-lower} gives sharpness.

(2) Fix $\sigma\le1/2$ and consider the dyadic Dirichlet polynomial
$D_N(s)=\sum_{N<n\le2N}n^{-s}$. Write $\norm{P}_{\Hs^p}=\norm{\Bl P}_{L^p(m)}$
for the Hardy space norm on Dirichlet polynomials. By Harper's first-moment
theorem~\cite{Harper}*{Theorem~1} and the triangle inequality applied to the
two partial sums, $\norm{D_N}_{\Hs^1}=o(\sqrt{N})$ (when $\sigma<1/2$, the
elementary bound $\norm{D_N}_{\Hs^1}\le\norm{D_N}_{\Hs^2}=\sqrt{N}$ already
suffices). On $0\le t\le1$, we have
\begin{align*}
  \mre\bigl(N^{it}D_N(\sigma+it)\bigr)
  &=\sum_{N<n\le2N}n^{-\sigma}\cos\bigl(t\log(n/N)\bigr)\\
  &\ge\cos(\log2)\sum_{N<n\le2N}n^{-\sigma}\gg_\sigma N^{1-\sigma}.
\end{align*}

For any nonzero Dirichlet polynomial $P$, radial monotonicity and Kronecker
equidistribution give $\norm{P}_0=\int_{\T^\infty}\log(1+\abs{\Bl P})\dd m$, so
$\norm{D_N/\norm{D_N}_{\Hs^1}}_0\le1$ by $\log(1+x)\le x$. Since
$u\mapsto\norm{uD_N}_0$ is continuous, strictly increasing, vanishes at $0$,
and diverges as $u\to\infty$, there is a scalar multiple $f_N$ of $D_N$ with
$\norm{f_N}_0=1$ and scaling factor at least $\norm{D_N}_{\Hs^1}^{-1}$. Then
$\inf_{0\le t\le1}\abs{f_N(\sigma+it)}\gg_\sigma N^{1-\sigma}/
\norm{D_N}_{\Hs^1}\to\infty$. For any $\tau\in\R$, the vertically shifted
polynomials $s\mapsto f_N(s-i\tau)$ preserve the gauge $\norm{\cdot}_0=1$ and
blow up uniformly on $\tau\le t\le\tau+1$, which rules out point evaluation at
every point of $\mre s=\sigma$ as well as any local logarithmic embedding on
that line.
\end{proof}

\section{Concluding remarks}\label{sec:concluding}

Let $C(\zeta)$ denote the best constant in $\log(1+\abs{F(\zeta)})\le
C(\zeta)\norm{F}_0$ for $F\in N(\D_1^\infty)$. Testing $F(w)=t\prod_{j\le
n}(1-\bar{\zeta}_jw_j)^{-2}$ ($t\to0^+$, then $n\to\infty$) yields
$C(\zeta)\ge\prod_{j\ge1}(1-\abs{\zeta_j}^2)^{-1}$, while testing
$F(w)=\exp(\lambda(u+w_j)/(u-w_j))$ with $u=\zeta_j/\abs{\zeta_j}$ (or any
$u\in\T$ if $\zeta_j=0$) and letting $\lambda\to\infty$ gives
$C(\zeta)\ge(1+\norm{\zeta}_\infty)/(1-\norm{\zeta}_\infty)$. On the prime
curve $\gamma(s)$ ($\sigma=\mre s>1/2$), applying the polynomial estimate of
\cref{lem:jensen,lem:prime-upper} to the radial approximants $H(r\circ w)$ of
an arbitrary $H\in N(\D_1^\infty)$ (as in the proof of
\cref{thm:dirichlet}~(1)) together with \cref{lem:prime-lower} determines the
exact order $C(\gamma(s))\asymp\zeta(2\sigma)(1+\log\zeta(2\sigma))$.

Two questions remain open. First, what is the optimal growth as
$\sigma_0\downarrow1/2$ of the local interval constant $M(\sigma_0)$ in
\cref{thm:dirichlet}~(1)? Applying the area submean inequality to
$u(s)=\log(1+\abs{f(s)})$ on the disc $\abs{s-s_*}<\delta$ centered at
$s_*=1/2+2\delta$ ($0<\delta<1/2$, whose vertical slices lie in $\mre
s\ge1/2+\delta$ and have length at most $2\delta\le1$) gives
\begin{equation*}
  u(s_*)\le\frac{2M(1/2+\delta)}{\pi\delta}\norm{f}_0;
\end{equation*}
testing the polynomials of \cref{thm:dirichlet}~(1) at $s_*$ therefore yields
$M(1/2+\delta)\gtrsim\log(1/\delta)$ as $\delta\downarrow0$. Second, it remains
open to characterize completely which pairs $(\omega,\zeta)$ with
$\int\log(1/\abs{z})\dd\omega=\infty$ and $\omega(\{0\})=0$ admit a bounded
Jensen density against $\omega^\infty$.

\subsection*{Acknowledgements}
AI assistance was used in developing and checking the arguments and in
preparing the exposition; the author has verified the proofs.

\end{document}